\documentclass[pdflatex,sn-mathphys-num]{sn-jnl}

\usepackage[utf8]{inputenc}
\usepackage{graphicx}%
\usepackage{multirow}%
\usepackage{amsmath,amssymb,amsfonts}%
\usepackage{amsthm}
\usepackage[english]{babel}
\usepackage{mathrsfs}%
\usepackage[title]{appendix}%
\usepackage{xcolor}%
\usepackage{textcomp}%
\usepackage{booktabs}%
\usepackage{algorithm}%
\usepackage{algorithmicx}%
\usepackage{algpseudocode}%
\usepackage{listings}%

\theoremstyle{thmstyleone}%
\newtheorem{propos}{Proposition}
\newtheorem{theorem}{Theorem}
\newtheorem{theorema}{Theorem}

\theoremstyle{thmstyletwo}%

\theoremstyle{thmstylethree}%

\begin{document}

\title[Article Title]{On the weighted sum of squares of the coefficients of Bloch functions}


\author*[1,2]{\fnm{Ramis} \sur{Khasianov}}\email{st070255@student.spbu.ru
}

\affil*[1]{\orgdiv{Mathematics and Mechanics Faculty}, \orgname{Saint Petersburg State University}, \orgaddress{\street{ Universitetskii prosp., 28D}, \city{Saint Petersburg}, \postcode{198504}, \state{} \country{Russia}}}

\affil[2]{\orgdiv{ Mathematics and Computer Science Faculty}, \orgname{Saint Petersburg State University}, \orgaddress{\street{Saint-Petersburg, Line~14 (Vasilyevsky Island), 29}, \city{Saint Petersburg}, \postcode{199178}, \state{} \country{Russia}}}


\abstract{In this article, we discuss the coefficients problems for Bloch functions. A general theorem on the sharp estimate of the weighted sum of the absolute values of squares of coefficients of Bloch functions is proved. Using this theorem, for  fixed $0<r\le 1/\sqrt{3},$ we improve a result of I.R.~Kayumov and K.-J. Wirths \cite{KWOnsum}, namely we improve the upper bound for the infimum of the set of numbers $a(r)$ such that the value $S_rf-a(r)|f^{\prime}(0)|^2,$ where $S_rf$ is the area functional, attains its maximum in the Bloch class at some monomial. The obtained estimate is asymptotically sharp as $r\rightarrow 0.$}




\maketitle

\section{Introduction}\label{sec1}

	Our work is devoted to the inequalities for the coefficient functionals in the Bloch class. This class is closely related to the problem of calculating the Bloch constant. Let $f$ be an analytic function in the disk $\mathbb{D}=\{z\in \mathbb{C}: |z|<1\},$ and let $B_f$ be the supremum of the set of numbers $r > 0$ with the following property. There exists a domain $\Omega \subset \mathbb{D}$ such that  the function $f$ is univalent on $\Omega$ and $f(\Omega)$ equals to a disk
of radius~$r.$

\begin{theorema}[A. Bloch, \cite{Bloch}]
The infimum of the numbers $B_f$ over all analytic
functions $f$ such that $f^{\prime}(0) = 1$ is positive.
\end{theorema}
The infimum of $B_f$ is called the Bloch constant $B.$ The sharp
value of the Bloch constant is not known. L. Ahlfors, H. Grunsky, M. Bonk, P. Gauthier, and H. Chen in their papers \cite{AhlfGr}, \cite{BonkConstant}, and \cite{Chen} obtained the following estimates for the Bloch constant:
		$$0.4332...= \frac{\sqrt{3}}{4}+2 \times 10^{-4} \leq B \leq \sqrt{\frac{\sqrt{3}-1}{2}} \cdot \frac{\Gamma\left(\frac{1}{3}\right) \Gamma\left(\frac{11}{12}\right)}{\Gamma\left(\frac{1}{4}\right)} =0.4718...$$
	E. Landau showed \cite{Lan} that it is sufficient to consider the problem of finding the Bloch constant only for functions with the properties $f^{\prime}(0)=1$ and
\begin{equation*}
(1-|z|^2)|f^{\prime}(z)|\le 1, \quad z\in \mathbb{D}.
\end{equation*}
Analytic functions  in the disk $\mathbb{D}$ that satisfy the condition $(1-|z|^2)|f^{\prime}(z)|<\infty, \: z\in \mathbb{D},$ are called Bloch functions. They form  the so-called Bloch class. This class becomes a Banach space, called the Bloch space, if we endow it with the following norm:
$$\|f\|_{\mathcal{B}}:=|f(0)|+\sup_{z\in \mathbb{D}}(1-|z|^2)|f^{\prime}(z)|.$$
For simplicity, we will consider the class $$\mathcal{B}:=\{f: \: (1-|z|^2)|f^{\prime}(z)|\le 1, \: z\in \mathbb{D}\}.$$
Note that all functions bounded by unity belong  to the class $\mathcal{B}.$ This follows from the Schwarz--Pick inequality, which states that if $\|f\|_{\infty}:=\sup_{z\in \mathbb{D}}|f(z)|\le 1,$ then
\begin{equation}\label{S-P}
    |f^{\prime}(z)|\le \dfrac{1-|f(z)|^2}{1-|z|^2}, \quad z\in \mathbb{D}.
\end{equation}
Our work is primarily devoted to the estimates for the sums of squares of the coefficients of Bloch functions. The following general theorem, which describes the coefficients of the Bloch functions, was formulated by V.V. Peller.
\begin{theorema}
1. If $f(z)=\sum_{n\ge 0}a_nz^n$ is a Bloch function, then
$$
\sup_n\sum_{k=2^n}^{2^{n+1}-1}|a_k|^2<\infty;
$$
2. If $\{d_n\}$ is a sequence of non-negative integers such that
$$
\sup_n\sum_{k=2^n}^{2^{n+1}-1}d_k^2<\infty,
$$
then there exists a Bloch function $f(z)=\sum_{n\ge 0}a_nz^n$ such that
$
| a_n|\ge d_n
$
for all $n\ge 0$.
\end{theorema}
This fact follows from the description of the Besov classes (and in particular Bloch classes) in terms of $L^\infty$-norms of convolutions with polynomials $W_n$ whose coefficients are concentrated on $[2^{n-1},2^{n+1}]$, grow linearly from $0$ to $1$
on $[2^{n-1},2^n]$ and decrease linearly from $1$ to $0$ on $[2^n,2^{n+1}]$. Such descriptions can be found in \cite{PelKh}. One should also use the well-known result of J.P. Kahane, Y. Katznelson and K. de Leeuw on the Fourier coefficients of bounded functions \cite{KKL} and S.V. Kislyakov's refinement of this result for the case of the space $H^\infty$ \cite{Kis}. In essence, Theorem B was proved in  \cite{Pel}.
If we are not interested in constants, then our results on the estimates of the sums of coefficients are the  consequences of Theorem B. We obtain inequalities for the sums of squares of coefficients with constants.

Let $f(z)=\sum_{n\ge 0}a_nz^n, \: z\in \mathbb{D},$ and $0\le r\le 1.$ We consider the estimates of functionals of the form
\begin{equation}\label{S_r^p}
S_r^pf:=\sum_{n\ge 1}n^p|a_n|^2r^{2n}.\end{equation}
Special cases of these functionals are
the area functional 
	$$S_rf:=S_r^1f=\sum_{n\ge 1}n|a_n|^2r^{2n}=\int_{r\mathbb{D}}|f^{\prime}(z)|^2\dfrac{dxdy}{\pi}=\dfrac{Area\{ f(r\mathbb{D})\}}{\pi}$$
	and $$S_r^2f:=\sum_{n\ge 1}n^2|a_n|^2r^{2n}=r^2\int_{0}^{2\pi}|f^{\prime}(re^{i\phi})|^2\dfrac{d\phi}{2\pi}.$$
Area functional is related to the inequalities for some quantities from probability theory, namely, in 2017, O. Ivrii and I.R. Kayumov showed \cite{Ivrii} that
$$\sigma^2_f \le \sup_{f\in \mathcal{B}}(1-r^2)r^{-2}S_rf, \quad 0\le r< 1,$$
where
$$
\sigma^2_f= \limsup _{r \rightarrow 1} \frac{1}{2 \pi|\log (1-r)|} \int_{|z|=r}|f(z)|^2|d z|
$$
is the asymptotic variance of the Bloch function $f.$ The asymptotic variance is related to Makarov's law of the iterated logarithm \cite{Makar}:
$$
\limsup _{r \rightarrow 1} \frac{\left|f^{\prime}\left(r e^{i \theta}\right)\right|}{\sqrt{\log \frac{1}{1-r} \log \log \log \frac{1}{1-r}}} \leq \sup _{f \in \mathcal{B}} \sqrt{\sigma_f^2} \quad \text { for almost all } \theta \in[0,2 \pi).
$$
In \cite{AreaKhas} the estimates of the area functional  in the class of bounded functions were obtained. 
\begin{theorema}
       If $s\in \mathbb{N}$ and $f$ is an analytic function in the disk $\mathbb{D}$, then
$$S_rf\le sr^{2s} \|f\|_{\infty}^2, \quad \dfrac{s-1}{s}\le r^2 \le \dfrac{s}{s+1}.$$
All extremal functions have the form $f(z)=Cz^s, \: C\in \mathbb{C}.$
\end{theorema}
In the same paper the following generalization of the last theorem was given:
      \begin{theorema}
      	Let $s \in \mathbb{N}_0, \: m\ge p\ge 0, \: f(z)=\sum_{n\ge 0}a_{mn+p}z^{mn+p},$  $r\ge 0,$ then
		$$S_rf\le  (ms+p) r^{2(ms+p)} \|f\|_{\infty}^2, \quad  \dfrac{m(s-1)+p}{ms+p} \le r^{2m} \le \dfrac{ms+p}{m(s+1)+p}.$$	
		The functions $f(z)=Cz^{ms+p}, \: C\in \mathbb{C}$ are extremal.
        \end{theorema}
    It would be interesting to know whether the previous theorem is true for $0\le m<~p?$

In 2019 I.R.~Kayumov and K.-J.~Wirths proved the following theorem on the  estimate of the functional $S_r^2:$
\begin{theorema}[I.R. Kayumov, K.-J. Wirths, \cite{KWOnsum}]\label{S_r^2}
Let $f\in \mathcal{B}, \: f_1(z)=\dfrac{3\sqrt{3}}{4}z^2,$ then
$$S^2_rf\le S^2_rf_1=\dfrac{27}{4}r^4, \quad \dfrac{2}{\sqrt{15}}\le r\le \dfrac{1}{\sqrt{3}}.$$
\end{theorema}
In Section \ref{sectweighted} we obtain a weighted generalization of Theorem \ref{S_r^2}.

We also mention the following question, related to the estimates of  sums of the coefficients of Bloch functions. In the work \cite{Wirths}, using the Cauchy integral formula, it was shown that
$$B_n:=\sup{\{|b_n|: f\in \mathcal{B}\}}=\dfrac{n+1}{2n}\Big(\dfrac{n+1}{n-1}\Big)^{\frac{n-1}{2}}, \quad n\ge 2.$$
For another proof of this fact, see (\cite{KWCoeffPr}, Corollary 2).
Let $n\ge 2.$ Is it true that for all $f(z)=\sum_{k\ge 1}b_kz^k\in \mathcal{B},$ the inequality
\begin{equation}\label{partial} 
\sum_{k=1}^{n}k|b_k|^2\le nB_n^2
\end{equation}
holds?
In the papers \cite{Areatype} and \cite{CoeffIneq} it was shown that this is true for $2\le n\le 6.$ In the work \cite{trunc} the authors showed that the inequality \eqref{partial} is true for all functions with non-negative coefficients.

In addition to the estimates for sums of squares  of the coefficients of analytic functions, estimates for sums  of coefficients are also studied. In 1914, H.~Bohr proved \cite{Bohr} the inequality for the majorant series in the class of bounded functions in the disk. Let $f(z)=\sum_{n\ge 0}a_nz^n,$ then
$$\sum_{n\ge0}|a_n|r^n\le \|f\|_{\infty}, \quad 0\le r\le 1/3.$$
Moreover, the constant $1/3$ is the best possible. 
This theorem has many generalizations and applications both for functions of one variable (see \cite{BhowDas}, \cite{Bombb}, \cite{Bomb}, \cite{Dixon05}, \cite{KhasBohrBloch}--\cite{AreaKhas}, \cite{KayumpLacun}) and its higher-dimensional analogues (see \cite{BPS}, \cite{BCG}, \cite{Ann.Math.}). In the works \cite{AreaKhas} and \cite{KPS} the problem on the  estimation of the majorant series in the Bloch class was considered. Namely, it was proved that if $f\in \mathcal{B}$ and $f(0)=0,$ then
\begin{equation}\label{BohrBloch}
\sum_{n\ge1}|a_n|r^n\le 1, \quad 0\le r\le 0.563777.
\end{equation}
To prove this fact, one can use the Cauchy-Bunyakovsky inequality, which reduces the problem on the majorant series to the estimating of the functional $S_r^p,$ defined by the equality \eqref{S_r^p}. Thus, our research is directly related to the Bohr-type inequalities in the Bloch class. In the paper \cite{KPS} it was also shown that the number $0.563777$ in the inequality \eqref{BohrBloch} cannot be replaced by a number greater than $0.624163.$

Other results devoted to estimates of sums of coefficients of Bloch functions can be found, for example, in \cite{AvkhKay}, \cite{KKW}, \cite{Analog} and \cite{Carles}. In the paper \cite{KWCoeffPr} a survey of studies on estimates of coefficients of the functions from the Bloch class is given. Other studies devoted to extremal problems in the Bloch class can be found, for example, in \cite{Roth}--\cite{Wirths}.

Our paper is organized as follows. In Section \ref{ch.extr} we describe the functions that are extremal in our problems. Chapter \ref{ch.coeff} is devoted to Bonk's method for estimation of the coefficients of Bloch functions. Using it, we prove the sharp inequality for the modulus of the third coefficient of the Bloch function in terms of the moduli of its first and second coefficients. In Section \ref{sectweighted} we prove a general theorem on estimation of the weighted sum of the squares of the moduli of the coefficients of the Bloch functions. In Section \ref{ch.area} we show that monomials cannot be  extremal functions in the problem on estimation of the area functional $S_r^2,$ defined by \eqref{S_r^p}. For fixed $0<r\le 1/\sqrt{3}$, we use the theorem proved in Section \ref{sectweighted} to improve  the result of I.R.~Kayumov and K.-J. Wirths on the calculating  the infimum of the set of numbers $a(r)$ such that the quantity $S_rf-a(r)|f^{\prime}(0)|^2,$ where $S_rf$ is the area functional, attains its maximum in the Bloch class at some monomial. We also show that the obtained estimate for $a(r)$ is asymptotically sharp as $r\rightarrow 0.$

\vspace{4mm}
\section{Extremal functions}\label{ch.extr}

In this section, we describe functions that will be often  extremal in our problems. Let $n\in \mathbb{N}$ and $$f_n(z)=\dfrac{n+2}{2n+2}\Big(\dfrac{n+2}{n}\Big)^{\frac{n}{2}}z^{n+1}, \quad z\in \mathbb{D}.$$
It is easy to check that
$$|f_n^{\prime}(z)|(1-|z|^2)=1, \quad |z|=\sqrt{\dfrac{n}{n+2}}.$$
Thus, for any function $f\in \mathcal{B},$
\begin{equation*}\label{f_n}
|f^{\prime}(z)|\le |f_n^{\prime}(z)|, \quad |z|=\sqrt{\dfrac{n}{n+2}}.
\end{equation*}
In our problems we will often need to vary the coefficient $a_1=f^{\prime}(0).$ Obviously, $f_n^{\prime}(0)=0, \: n\in \mathbb{N}.$ Therefore, we will need the following construction.
Let
$$g_a(z)=\dfrac{z-a}{1-\bar{a}z}, \quad a\in \mathbb{D},$$
be a conformal automorphism of the disk. Recall that the set $\{z:\: |g_a(z)|=R\}, \: R>0,$ is called the hyperbolic circle. It is also a Euclidean circle, but with a different center and radius (for more information on the Lobachevsky geometry model in the disk, see, for example, \cite{FBP}). On the hyperbolic circle $|g_a(z)|=\sqrt{\dfrac{n}{n+2}}$ we have
\begin{align}\label{extremal}\nonumber
|(f_n\circ g_a)^{\prime}(z)|=|f_n^{\prime}(g_a(z))|\cdot |g_a^{\prime}(z)| \\
= |f_n^{\prime}(g_a(z))|\cdot \dfrac{1-|g_a(z)|^2}{1-|z|^2}= \dfrac{1}{1-|z|^2}.
\end{align}
Here we used the Schwarz--Pick inequality \eqref{S-P},
and also the fact that it turns to the equality for conformal automorphisms of the disk.
Thus, for any function $f\in \mathcal{B}$, we have the following majorization on the hyperbolic circle:
$$|f^{\prime}(z)|\le |(f_n\circ g_a)^{\prime}(z)|, \quad |g_a(z)|=\sqrt{\dfrac{n}{n+2}}.$$

\vspace{4mm}
    \section{Coefficients estimates}\label{ch.coeff}
    Let us formulate the theorem that allows us to obtain sharp inequalities for the coefficients of the Bloch functions.
\begin{theorema}[M. Bonk, \cite{BonkDiss}]\label{thmA}
Let the function $f_c$ satisfy the condition
\begin{equation*}
    |f_c^{\prime}(z)|(1-|z|^2)=1, \quad z\in \Gamma,
\end{equation*}
where $\Gamma \subset \mathbb{D}$ is a Jordan curve. Let $r$ be a rational function injective in $\overline{\mathbb{D}}$ such that $r(\partial \mathbb{D})=\Gamma.$ Let $s: \partial\mathbb{D} \rightarrow \mathbb{R}_{\ge0}$ be a continuous function  that is not vanishing identically.

Then for all $f\in \mathcal{B}$ we have
\begin{equation}\label{Bonk}
\bigg|\int_{0}^{2\pi}\dfrac{f(r(e^{it}))}{f_c(r(e^{it}))}\cdot s(e^{it})dt\bigg|\le \int_{0}^{2\pi} s(e^{it})dt
\end{equation}
and
$$\Re{\int_{0}^{2\pi}\dfrac{f(r(e^{it}))}{f_c(r(e^{it}))}\cdot s(e^{it})dt}\le \int_{0}^{2\pi} s(e^{it})dt.$$
 Equality concerning the real part occurs if and only if $f=f_c$ and concerning
 the modulus, if and only if $f$ equals $f_c$ or a rotation of this function.
\end{theorema}

It is often convenient to take $f_c=f_n\circ g_a.$ The following theorem can be proved by Bonk's method. We will use it in what follows.

\begin{theorema}[K.-J. Wirths, \cite{Wirths}]\label{Wirths}
Let $f(z)=\sum_{n\ge 1}a_nz^n \in \mathcal{B}$ and $a\in [0,1/\sqrt{3}]$ be chosen such that
$$|a_1|=\frac{3 \sqrt{3}}{2} a(1-a^2).$$
Then the following inequality holds:
$$
\left|a_2\right| \leq \frac{3 \sqrt{3}}{4}(1-3 a^2)(1-a^2).
$$
Equality occurs if $f=f_1\circ g_a$ or its rotations.
\end{theorema}
In \cite{BonkDiss} for some values of $|f^{\prime}(0)|$ the sharp estimate of $|f^{\prime \prime \prime}(0)|$ in terms of $|f^{\prime}(0)|$ was found: 
\begin{theorema}[M. Bonk, \cite{BonkDiss}]
Let $f(z)=\sum_{n\ge 1}a_nz^n \in \mathcal{B}$ and $|a_1|\le \dfrac{37-8\sqrt{10}}{27}=0.43...$ Let $a\in [0,(13-4\sqrt{10})/3]$ be chosen such that
$$|a_1|=\dfrac{16a}{(1-a^2+\sqrt{1+14a^2+a^4})^2}.$$
Then the following sharp inequality holds:
$$
\left|a_3\right| \leq \dfrac{16/3}{(1-a^2+\sqrt{1+14a^2+a^4})^2}.
$$
\end{theorema}
We use the Bonk method to prove the estimates for the absolute value of the third coefficient in terms of the absolute values of the first and second coefficients of the Bloch function with some restriction for the first three  coefficients.
\begin{theorem}
Let $f(z)=\sum_{n\ge 1}a_nz^n \in \mathcal{B}$ be a function  with the property
\begin{equation*}
\arg{a_1}=\arg{a_2}-\pi=\arg{a_3}.\end{equation*}
Let $a\in [0,1/\sqrt{2}]$ be chosen such that
$$|a_1|=4a^2(1-a^2).$$
Then the following inequality holds:
\begin{equation}\label{a_2a_3}
|a_3|\le \dfrac{4}{3}(a^2-1)(14a^4-10a^2-1)-\dfrac{2a(4a^2-3)}{2a^2-1}|a_2|.
\end{equation}
The inequality is sharp for $0 \le a \le \sqrt{\frac{4-\sqrt{6}}{10}}=0.39376...$ Equality occurs if and only if $f=f_2\circ g_a$ or its rotations.
\end{theorem}
\begin{proof}
 Let
us consider the integral on the left-hand side in the inequality \eqref{Bonk} for the functions ${f}$ and $f_c(z)=(f_2\circ g_a)(z).$ We make the substitution $w=e^{it}:$
$$\dfrac{1} {2\pi}\int_{0}^{2\pi}\dfrac{{f}^{\prime}(r(e^{it}))}{f_c^{\prime}(r(e^{it}))}s(e^{it})dt=\dfrac{1}{2\pi}\int_{|w|=1}\dfrac{{f}^{\prime}(r(w))}{f_c^{\prime}(r(w))}\dfrac{s(w)}{iw}dw.$$
Let us proceed to the  integration over the hyperbolic circle:
$$\dfrac{w}{\sqrt{2}}=\dfrac{z-a}{1-az} \quad \Longrightarrow \quad z=\dfrac{w/\sqrt{2}+a}{1+aw/\sqrt{2}}=:r(w).$$
Note that
$$r(\partial\mathbb{D})=\{z\in \mathbb{D}: \: |g_{a}(z)|=1/\sqrt{2}\}=:\Gamma_a.$$
 It follows from the equality \eqref{extremal} that
$$(1-|z|^2)|f_c^{\prime}(z)|=1, \quad z\in \Gamma_a.$$
After the substitution, the integral takes the form
$$\dfrac{1}{2\sqrt{2}\pi i}\int_{\Gamma_a}\dfrac{{f}^{\prime}(z)}{w^3}s(w)dz.$$
Choosing
$$s(w):=\dfrac{w^3}{(w+\sqrt{2}a)^3(1+\sqrt{2}aw)^3}\ge 0, \quad |w|=1,$$
we get
$$\dfrac{1}{8\pi i (1-a^2)^3}\int_{\Gamma_a}\dfrac{{f}^{\prime}(z)(1-az)^6}{z^3\cdot (1+az-2a^2)^3}dz.$$
Since $a\in [0,1/\sqrt{2}],$ the point $z=0$ lies inside the disk $|g_{a}(z)|\le 1/\sqrt{2},$ and the root of the equation $1+az-2a^2=0$ lies outside the disk $|g_{a}(z)|\le 1/\sqrt{2}.$ Denote
$$h(z)=\dfrac{{f}^{\prime}(z)(1-az)^6}{ (1+az-2a^2)^3}.$$
By the fundamental residue theorem,
\begin{multline*}
\dfrac{1}{8\pi i (1-a^2)^3}\int_{\Gamma_a}\dfrac{h(z)}{z^3}dz=\dfrac{h^{\prime\prime}(0)}{8(1-a^2)^3}
\\ \\=\dfrac{12a(8a^4-10a^2+3)\cdot a_2+24a^4(-20a^4+32a^2-13)(1-a^2)e^{i\arg{a_1}}-6(1-2a^2)^2\cdot  a_3}{8(1-a^2)^3(2a^2-1)^5}. 
\end{multline*} 
We can similarly obtain that 
\begin{align*} 
\dfrac{1}{2\pi}\int_{0}^{2\pi}s(e^{it})dt= 
\dfrac{1}{2\pi i(1-a^2)^2}\int_{\Gamma_a}\dfrac{(z-a)^2(1-az)^2}{z^3\cdot(1+az-2a^2)^3}dz \\ \\ = \dfrac{-(4a^8-11a^4+6a^2+1)}{(1-a^2)^2(2a^2-1)^5}. \quad 
\end{align*} 
According to Bonk's theorem, 
\begin{multline}
\label{result} 
\big|12a(8a^4-10a^2+3)\cdot |a_2|e^{i(\arg{a_2}-\arg{a_1})}+24a^4(-20a^4+32a^2-13)(1-a^2)
\\ -6(1-2a^2)^2\cdot |a_3| e^{i(\arg{a_3}-\arg{a_1})}\big| 
 \le 8(1-a^2)(4a^8-11a^4+6a^2+1). 
\end{multline}
Since $\arg{a_1}=\arg{a_2}-\pi=\arg{a_3}$ and for $a\in [0,1/\sqrt{2}]$
$$8a^4-10a^2+3 \ge 0 \hspace{4mm} \text{and} \hspace{4mm} -20a^4+32a^2-13\le 0 $$
the absolute value in the inequality \eqref{result} expands with minus sign. Now simple algebra leads to the desired inequality.

Let us show that the function $f_2\circ g_a$ satisfies the conditions of the theorem for $a\in \big[0,\sqrt{\frac{4-\sqrt{6}}{10}}\big]$. Let
$$(f_2\circ g_a)(z)=\dfrac{4}{3}\Big(\dfrac{z-a}{1-az}\Big)^3=\sum_{n\ge 1}a_nz^n.$$
We calculate the  first three coefficients of this function:
\begin{align*}
a_1=4a^2(1-a^2), \\
a_2=-4a(1-2a^2)(1-a^2), \\
a_3=\dfrac{4}{3}(1-a^2)(10a^4-8a^2+1).
\end{align*}
Obviously, for $a\in \big[0,\sqrt{\frac{4-\sqrt{6}}{10}}\big],$ \: $\arg{a_1}=\arg{a_2}-\pi=\arg{a_3}=0.$ It follows from the equality condition in Bonk's theorem that the inequality \eqref{a_2a_3} turns to the equality only for the rotations of the function $f_2\circ g_a.$  The theorem is proved.
\end{proof}

\vspace{4mm}
\section{Estimates of the weighted sums of squares of coefficients}\label{sectweighted}
Let us formulate a theorem on estimates for the weighted sums of squares of coefficients of Bloch function.
\begin{theorema}[F.G. Avkhadiev, I.R. Kayumov, \cite{AvkhKay}]
Let $f\in \mathcal{B}.$ Then for any non-increasing sequence $\delta_n\ge 0,$ such that $\sum_{n\ge 1}\delta_n<\infty,$ the inequality
$$\sum_{n\ge 1}n\delta_n|a_n|^2\le e\sum_{n\ge 1}\delta_n.$$
holds. \end{theorema}
We obtain sharp estimates for  similar sum of squares of coefficients. In particular, our theorem implies Theorem \ref{S_r^2}. Another consequence of this theorem, related to  the estimates of the area functional, will be given in Section \ref{ch.area}. \begin{theorem} \label{weighted}
Let $f(z)=\sum_{n\ge 1}a_nz^n\in \mathcal{B}.$ Let the non-negative weights $c_n, n\ge 1,$ satisfy the following conditions: $c_n\ge c_{n+1}, n\ge 2$ and $\dfrac{c_1-c_3}{c_2-c_3}\le \dfrac{9}{4}.$

Then the sharp inequality $$\sum_{n\ge 1}\dfrac{c_n}{3^n}n^2|a_n|^2\le \dfrac{3}{4}c_2$$ is valid.
The inequality turns to the equality only for the rotations of function $f_1.$
\end{theorem}

\begin{proof}[Proof]
Since $f\in \mathcal{B},$ then
$$|f^{\prime}(re^{it})|\le \dfrac{1}{1-r^2}, \quad 0\le r\le 1,\:\: 0\le t<2\pi.$$
We integrate the last inequality over the circle:
$$\dfrac{1}{2\pi}\int_{0}^{2\pi} |f^{\prime}(re^{it})|^2dt\le \dfrac{1}{(1-r^2)^2}, \quad 0\le r\le 1.$$
By Parseval's equality,
$$S_r^2f=\sum_{n\ge 1}n^2|a_n|^2r^{2n}\le \dfrac{r^2}{(1-r^2)^2}, \quad 0\le r<1.$$
The last inequality turns to the equality if and only if $r=\sqrt{\frac{n}{n+2}}$ and $f=f_n$ (I.R. Kayumov, K.-J. Wirths, \cite{KWCoeffPr}). In particular, $S^2_{\frac{1}{\sqrt{3}}}f\le S_{\frac{1}{\sqrt{3}}}^2f_1=\dfrac{3}{4}.$
Denote $(S^2_rf)_n=\sum_{k=1}^{n}k^2|a_k|^2r^{2k}.$  It is obvious that for all $n\in \mathbb{N},$ the inequality $\Big(S^2_{\frac{1}{\sqrt{3}}}f\Big)_n\le S_{\frac{1}{\sqrt{3}}}^2f_1=\dfrac{3}{4}$ holds. Consider the  following sum:
\begin{multline*}
\sum_{n= 1}^N\dfrac{c_n}{3^n}n^2|a_n|^2=\dfrac{c_1}{3}|a_1|^2+\dfrac{4c_2}{9}|a_2|^2+\sum_{n= 3}^Nc_n\cdot \Big(\Big(S^2_{\frac{1}{\sqrt{3}}}f\Big)_n-\Big(\Big(S^2_{\frac{1}{\sqrt{3}}}f\Big)_{n-1}\Big) 
\\ \\ =\dfrac{c_1}{3}|a_1|^2+\dfrac{4c_2}{9}|a_2|^2+\sum_{n= 3}^{N-1}(c_n-c_{n+1})\cdot \Big(S^2_{\frac{1}{\sqrt{3}}}f\Big)_n+c_{N}\Big(S^2_{\frac{1}{\sqrt{3}}}f\Big)_N-c_3\cdot\Big(S^2_{\frac{1}{\sqrt{3}}}f\Big)_2
\\ \\ \le \dfrac{1}{3}(c_1-c_3)|a_1|^2+\dfrac{4}{9}(c_2-c_3)|a_2|^2+\dfrac{3}{4}c_3.
\end{multline*}
In the last inequality, we used the fact that $c_n\ge c_{n+1}, n\ge 2$ and $\Big(S^2_{\frac{1}{\sqrt{3}}}f\Big)_n\le \dfrac{3}{4}.$
We choose $a\in [0,1/\sqrt{3}]$ such that
$|a_1|=\frac{3 \sqrt{3}}{2} a(1-a^2).$
Theorem \ref{Wirths} states that
$$
\left|a_2\right| \leq \frac{3 \sqrt{3}}{4}(1-3 a^2)(1-a^2).
$$

Therefore,
\begin{align*}
\sum_{n\ge 1}\dfrac{c_n}{3^n}n^2|a_n|^2\le \dfrac{9}{4}a^2(1-a^2)^2(c_1-c_3)
\\ +\dfrac{3}{4}(1-3a^2)^2(1-a^2)^2(c_2-c_3)+\dfrac{3}{4}c_3=:D(a).
\end{align*}
The inequality $D(a)\le \dfrac{3}{4}c_2$ is equivalent to the following:
$$\dfrac{9}{4}a^2(1-a^2)^2\dfrac{c_1-c_3}{c_2-c_3} +\dfrac{3}{4}\big((1-3a^2)^2(1-a^2)^2-1\big)\le 0.$$
It is sufficient to prove this inequality for $\dfrac{c_1-c_3}{c_2-c_3}=\dfrac{9}{4}.$ Let $t=a^2.$ For $t\in [0,1/3],$ let
\begin{align*}
Q(t):=\dfrac{81}{16}t(1-t)^2 +\dfrac{3}{4}\big((1-3t)^2(1-t)^2-1\big) \\
= \dfrac{3}{16}t(1-3t)^2(4t-5).
\end{align*}
Obviously, $Q(t)\le 0, \: 0\le t\le 1/3.$ The theorem is proved.
\end{proof}

\vspace{4mm}
\section{Area functional estimates}\label{ch.area}
First, we prove that in the problem on the estimation of the area functional $S_r$, the function $f_1(z)=\dfrac{3\sqrt{3}}{4}z^2$ cannot be extremal for $r\in (0, 1/\sqrt{3}).$

\begin{propos}
Let $r\in (0,1/\sqrt{3})$ and $a(r)=1/\sqrt{3}-r.$
Then
$S_{r}(f_1\circ g_{a(r)})>S_rf_1.$
\end{propos}

\begin{proof}
Let us calculate the coefficients of the function $$(f_1\circ g_a)(z)=\dfrac{3\sqrt{3}}{4}\Big(\dfrac{z-a}{1-az}\Big)^2=\sum_{n\ge 0}a_nz^n, \quad 0<a<1/\sqrt{3}:$$
\begin{align*}
a_1=\dfrac{-3\sqrt{3}}{2}a(1-a^2)<0,
\\ a_n=\dfrac{3\sqrt{3}}{4}(1-a^2)\big(n(1-a^2)-(1+a^2)\big)a^{n-2}>0, \quad n\ge 2.
\end{align*}
Then
\begin{multline}\label{S_r(f_1...)} 
S_r(f_1\circ g_a)=\dfrac{27}{4}a^2(1-a^2)^2r^2 
+ \dfrac{27}{16}(1-a^2)^2\sum_{n\ge 2}n\big(n(1-a^2)-(1+a^2)\big)^2a^{2n-4}r^{2n} 
\\ = \dfrac{27}{4}a^2(1-a^2)^2r^2+ 
\dfrac{27}{8}(1-a^2)^2r^4\dfrac{-2a^{10}r^6+8a^8r^4-12a^6r^2+9a^4+2a^2(r^2-3)+1}{(1-(ar)^2)^4}.
\end{multline}
Thus, the inequality $S_r(f_1\circ g_a)>S_rf_1=\dfrac{27}{8}r^4$ is equivalent to the following:
$$h(r):=a^6r^2(r^8-1)-2a^4(2r^8+r^4-4r^2+1)+2a^2(3r^6+2r^4-7r^2+2)-6r^4+8r^2-2<0.$$
If $r\in (0,0.2),$ then 
\begin{align*}
 -2a^4(2r^2+r^4-4r^2+1)\le -2a^4(-4r^2+1)\le -2a^4(-4\cdot 0.2^2+1), 
\\ 2a^2(3r^6+2r^4-7r^2+2)\le 2a^2(3\cdot0.2^6+2\cdot0.2^4+2)
\\ \text{and} 
-6r^4+8r^r-2< 8\cdot 0.2^2-2.
\end{align*}

Since $a^6r^2(r^8-1)\le0,$ then substituting $a=1/\sqrt{3}-r,$ we obtain
\begin{align*}
    h(r)<-2a^4(-4\cdot 0.2^2+1)+2a^2(3\cdot0.2^6+2\cdot0.2^4+2)+8\cdot0.2^2-2 \\ \le -2(1/\sqrt{3}-0.2)^4(-4\cdot 0.2^2+1)+2\cdot\frac{1}{3}(3\cdot 0.2^6+2\cdot 0.2^4+2)+8\cdot 0.2^2-2=-0.37...<0.
    \end{align*}
Now let $r\in [0.2, 1/\sqrt{3}).$ It is easy to show that $2r^8+r^4> -1+3r^2,$ therefore $-2a^4(2r^8+r^4-4r^2+1)<2a^4r^2<2ar.$ Note that $3r^6+2r^4\le 5r^2.$ Hence $2a^2(3r^6+2r^4-7r^2+2)\le 4a^2(1-r^2)<4a(1-r^2).$ Since $a^6r^2(r^8-1)<0,$ then substituting $a=1/\sqrt{3}-r,$ we obtain the estimate
\begin{align*}
h(r)<(1/\sqrt{3}-r) q(r):=2(1/\sqrt{3}-r)r+4(1/\sqrt{3}-r)(1-r^2)-6r^4+8r^2-2,
\end{align*}
whence $q(r)=6r^3+2(\sqrt{3}-2)r^2-4r-2(\sqrt{3}-2).$ Let us calculate the values of the function $q$ at the boundary points of the interval  under consideration: $q(0.2)=-0.23...<0,$ \:$q(\frac{1}{\sqrt{3}})=\frac{8}{3}-2\sqrt{3}<0.$ Since $q^{\prime\prime}(r)=36r+4(\sqrt{3}-2)> 0$ on the interval $[0.2, 1/\sqrt{3})$, then the function $q$ is convex there.  Therefore $$h(r)<(1/\sqrt{3}-r) q(r)<0, \quad 0.2\le r<1/\sqrt{3}.$$ The proposition  is proved.
\end{proof}
In the paper \cite{KWOnsum} the following inequality was proved:
\begin{theorema}[I.R. Kayumov, K.-J. Wirths, \cite{KWOnsum}] \label{C(r)>0}
    	Let $f\in \mathcal{B},$ then
$$S_rf-|f^{\prime}(0)|^2r^2=\sum_{n\ge 2}n|a_n|^2r^{2n}\le S_rf_1=\dfrac{27}{8}r^4, \quad 0\le r\le 1/\sqrt{3}.$$
\end{theorema}
Let $r\in (0, 1/\sqrt{3}].$ Denote by $C(r)$ the supremum of the set of numbers $c(r)$ such that for all functions $f\in \mathcal{B}$ the inequality
\begin{equation} \label{c(r)}
c(r)\cdot |a_1|^2+\sum_{n\ge 2}n|a_n|^2r^{2n}\le S_rf_1=\dfrac{27}{8}r^4, \quad 0 \le r\le \dfrac{1}{\sqrt{3}}
\end{equation}
holds.
 It follows from Theorem \ref{C(r)>0} that $C(r)\ge 0.$
Using  Theorem \ref{weighted}, we give an improved estimate of $C(r)$ for all $r\in(0,1/\sqrt{3}],$ which is asymptotically sharp as $r \rightarrow 0.$
\begin{theorem}
Let $C(r)$ be the function defined above. Then
\begin{align*}
C(r)\ge \dfrac{3}{8}r^4(9-10r^2), \quad 0\le r\le 1/\sqrt{3}
\\ and \quad C(r)\sim S_rf_1=\dfrac{27}{8}r^4, \quad r \rightarrow 0.
\end{align*}
\end{theorem}
\begin{proof}
The lower bound $C(r)\ge \dfrac{3}{8}r^4(9-10r^2)$ can be easily obtained by choosing in Theorem \ref{weighted} $c_1=\frac{9}{8}r^4(9-10r^2)$ and $c_n=\frac{3^n}{n}r^{2n}, \:n\ge 2.$

Let us show that $C(r)\sim \dfrac{27}{8}r^4, \: r \rightarrow 0.$
Let $(f_1\circ g_{1/\sqrt{3}})(z)=\sum_{n\ge 0}a_nz^n.$ We choose $c(r)>\dfrac{27}{8}r^4-\big(S_r(f_1\circ g_{1/\sqrt{3}})-r^2\big).$ Considering that in this case $a_1=1,$ we get
$$ c(r)+\sum_{n\ge 2}n|a_n|^2r^{2n}> S_rf_1=\dfrac{27}{8}r^4, \quad 0 < r\le \dfrac{1}{\sqrt{3}}.
$$
Hence,
\begin{align*}
\dfrac{3}{8}r^4(9-10r^2)\le C(r)\le \dfrac{27}{8}r^4-\big(S_r(f_1\circ g_{1/\sqrt{3}})-r^2\big)
\\ \Longleftrightarrow \quad1\le \dfrac{C(r)}{\dfrac{3}{8}r^4(9-10r^2)}\le \dfrac{\dfrac{27}{8}r^4-\big(S_r(f_1\circ g_{1/\sqrt{3}})-r^2\big)}{\dfrac{3}{8}r^4(9-10r^2)}.
\end{align*}
We find the limit of the fraction on the right-hand side of the last inequality using the calculation from \eqref{S_r(f_1...)}:
$$
\lim_{r\rightarrow 0+}\dfrac{\dfrac{27}{8}r^4-\big(S_r(f_1\circ g_{1/\sqrt{3}})-r^2\big)}{\dfrac{3}{8}r^4(9-10r^2)}=\lim_{r\rightarrow0+}\dfrac{\dfrac{27}{8}r^4+\dfrac{3}{2}r^4\dfrac{o(r)}{(1-r^2/3)^4}}{\dfrac{27}{8}r^4+o(r^4)}.
$$
Obviously, the last limit is equal to one, so $C(r)\sim \dfrac{3}{8}r^4(9-10r^2)\sim \dfrac{27}{8}r^4, \: r\rightarrow 0.$
\end{proof}

\vspace{4mm}
Let us find the upper bounds for the function $C(r)$ for different $r.$ Let $(f_1\circ g_a)(z)=\sum_{n\ge 0}a_nz^n.$ Then
$$ c(r)\cdot\dfrac{27}{4}a^2(1-a^2)^2+\sum_{n\ge 2}n|a_n|^2r^{2n}> S_rf_1=\dfrac{27}{8}r^4, \quad 0 < r\le \dfrac{1}{\sqrt{3}}
$$
for $c(r)>\dfrac{\dfrac{27}{8}r^4-\big(S_r(f_1\circ g_{a})-\dfrac{27}{4}a^2(1-a^2)^2r^2\big)}{\dfrac{27}{4}a^2(1-a^2)^2}.$
Therefore,
\begin{multline}\label{inf}
C(r)\le \inf_{0< a\le 1/\sqrt{3}} \dfrac{\dfrac{27}{8}r^4-\big(S_r(f_1\circ g_{a})-\dfrac{27}{4}a^2(1-a^2)^2r^2\big)}{\dfrac{27}{4}a^2(1-a^2)^2}
\\ = \inf_{0<a\le 1/\sqrt{3}} \dfrac{\dfrac{27}{8}r^4-\dfrac{27}{8}(1-a^2)^2r^4\dfrac{-2a^{10}r^6+8a^8r^4-12a^6r^2+9a^4+2a^2(r^2-3)+1}{(1-(ar)^2)^4}}{\dfrac{27}{4}a^2(1-a^2)^2}
\end{multline}
Denote by $C_l(r)=\dfrac{3}{8}r^4(9-10r^2)$ the lower bound for $C(r),$ and by $C_u(r)$ the upper bound for $C(r),$ which is equal to the infimum on the right-hand side of the inequality \eqref{inf}. Let us denote the corresponding number $a$ at which this infimum is attained by $a_u(r).$ Using Wolfram Mathematica, we find the values of $C_u(r)$ and $a_u(r)$ for different $r:$

\vspace{3mm}
 \begin{center}
\begin{tabular}{@{}llll@{}}
\toprule
$r$ & $C_l(r)$  & $C_u(r)$ & $a_u(r)$\\
\midrule
0.57735...    & 0.23611...   & 0.33333...  & 0  \\
0.55    & 0.20503...   & 0.28188...  & 0.33017...  \\
0.5    & 0.15234...   & 0.19871...  & 0.44896...  \\
0.45    & 0.10725...   & 0.13297...  & 0.49857...  \\
0.4    & 0.07104...   & 0.08410...   &0.52624... \\
0.35    & 0.04375...   & 0.04973...  & 0.54363... \\
0.3   & 0.02460...   & 0.02701...  & 0.55528...  
\\0.25    & 0.01266...   & 0.01308...  & 0.56334... 
\\0.2    & 0.00516...   & 0.00537... & 0.56898... 
\\0.15    & 0.00166...  & 0.00170...  & 0.57287...  
\\0.1    & 0.00033...   & 0.00033...  & 0.57543...  
\\0.05    & 0.00002...   & 0.00002...  & 0.57688... \\
\botrule
\end{tabular}
\end{center}

\vspace{4mm}

\bmhead{Acknowledgements} 
The author thanks the referees for careful reading of my paper and for useful comments.

The results of Sections \ref{ch.coeff} and \ref{sectweighted} were supported by Ministry of Science and Higher
 Education of the Russian Federation (agreement N 075-15-2024-631) and the Foundation for the 
Development of Theoretical Physics and Mathematics "BASIS" projects N 22-7-2-21-2.
 The results of Section \ref{ch.area} were obtained with the support of the Russian Science Foundation projects 
N 23-11-00153.

\end{document}